\documentclass[11pt, reqno]{amsart}

\usepackage{amssymb,latexsym,amsmath,amsfonts,amsthm}
\usepackage{mathrsfs}
\usepackage{enumitem}
\usepackage[usenames]{color}
\usepackage{hyperref}
\usepackage{comment}

\numberwithin{equation}{section}

\theoremstyle{definition}
\newtheorem{definition}{Definition}[section]

\theoremstyle{remark}
\newtheorem{remark}[definition]{Remark}

\theoremstyle{plain}
\newtheorem{theorem}[definition]{Theorem}
\newtheorem{result}[definition]{Result}
\newtheorem{lemma}[definition]{Lemma}

\newtheorem{example}[definition]{Example}

\newcommand\pd[3]{\frac{\partial^{{#3}}{#1}}{{#2}}}

\newcommand{\Lev}{\mathscr{L}}
\newcommand{\av}{\mathscr{A}}
\newcommand\dball[3]{B_{{{#1}}^{{#2}}_{{#3}}}}
\newcommand{\bdy}{\partial}

\newcommand{\D}{\mathbb{D}}

\newcommand{\smoo}{\mathcal{C}}

\newcommand{\bcdot}{\boldsymbol{\cdot}}

\newcommand\hhull[2]{\widehat{\,\overline{{#1}}\,}_{\mathcal{O}({#2})}}
\newcommand{\btl}{\blacktriangleleft}

\newcommand{\Z}{\mathbb{Z}}

\newcommand{\Cn}{\mathbb{C}^n}

\newcommand{\C}{\mathbb{C}} 
\newcommand{\R}{\mathbb{R}}

\newcommand{\wht}{\widehat}
\newcommand{\wt}{\widetilde}
\newcommand{\cp}{\mathbb{C}\mathbb{P}}
\newcommand{\G}{\mathbb{G}}

\definecolor{DPurple}{rgb}{0.46,0.2,0.69}

\begin{document}

\title{On the Carath{\'e}odory topology}

\author{Sudip Dolai}
\address{Department of Mathematics, Indian Institute of Science, Bangalore 560012, India}
\email{sudipdolai@iisc.ac.in}

\begin{abstract}
In this paper, we give a general sufficient condition for a relatively compact domain $\Omega$
in an arbitrary complex manifold $X$, where $X$ does not necessarily admit a holomorphic embedding
into $\C^N$ for some $N\geq \dim_{\C}(X)$, to be Carath{\'e}odory hyperbolic and for
${\rm top}(\Omega)={\rm top}(C_{\Omega})$ (where ${\rm top}(C_{\Omega})$ is the metric topology
induced by $C_{\Omega}$). We also establish the equality ${\rm top}(X)={\rm top}(C_X)$
for several classes of complex manifolds and analytic spaces $X$. Next, we study the behaviour
of the Carath{\'e}odory distance under a finite holomorphic covering map between analytic spaces.
\end{abstract}


\maketitle

\vspace{-0.5cm}
\section{Introduction and statement of results}\label{S: intro}
This paper is motivated by the problem of determining when, given an analytic space $X$, or even a
complex manifold, on which the Carath{\'e}odory pseudodistance is an actual distance, it induces the
natural topology on $X$. To proceed further, let us define the Carath{\'e}odory pseudodistance
(in what follows, $\D$ is the unit disc with center at $0\in\C$ and $\mathcal{O}(X, \D)$ is the
set of all holomorphic functions from $X$ to $\D$).
\begin{definition}
Let $X$ be an analytic space. The \emph{Carath{\'e}odory pseudodistance} for $X$ is defined as
\begin{align*}
   C_X(x,y) :=\,&\sup\left\{\tanh^{-1}\!\!\Bigg(\left|\frac{f(y)-f(x)}{1-\overline{f(x)}f(y)}\right|\Bigg): 
  f\in \mathcal{O}(X, \D)\right\}\\
  =\,&\sup\{\tanh^{-1}\left(|f(y)|\right): 
  f\in \mathcal{O}(X, \D) \text{ and } f(x)=0\}
\end{align*}
for any $x,y \in X$.
\end{definition}

An analytic space $X$ is said to be \emph{Carath{\'e}odory hyperbolic} if $C_X$ is a distance on $X$. For a
Carath{\'e}odory hyperbolic space $X$, ${\rm top}(C_X)$ will denote the topology induced by the
Carath{\'e}odory distance on $X$. Apart from the Carath{\'e}odory distance being invariant under
biholomorphic maps, it has many other very useful properties. E.g., for any fixed $x_0\in X$,
$C_X(x_0,\bcdot)$ is a plurisubharmonic function on $X$.
However, $C_X$ has the disadvantage that, in general, ${\rm top}(C_X)\varsubsetneq {\rm top}(X)$,
where ${\rm top}(X)$ denotes the natural topology of the analytic space $X$.
Indeed, this is even seen for Carath{\'e}odory hyperbolic pseudoconvex domains in $\C^n$ when
$n\geq 3$; see \cite[Section~2.4]{jarnickipflug:idca93}.%
\smallskip

However, we have ${\rm top}(C_X)={\rm top}(X)$ in the following notable
situation: \emph{if $\Omega$ is a bounded domain in $\C^n$, then ${\rm top}(C_\Omega)={\rm top}(\Omega)$}. It is thus natural to seek conditions on $\Omega$ and $X$, where $X$ is a complex
manifold and $\Omega$ is a relatively compact domain in $X$, such that ${\rm top}(C_\Omega)=
{\rm top}(\Omega)$. This is the motivation behind Theorem~\ref{T: general}. 
This task is not straightforward since
the presence of compact analytic sets of positive dimension in $\Omega$ would obstruct $\Omega$
from even being Carath{\'e}odory hyperbolic. This explains one of the conditions in the
following theorem (the notation used below will be clarified in Section~\ref{S: spsh_spcx}).

\begin{theorem}\label{T: general}
Let $X$ be a complex manifold and let $\Omega\varsubsetneq X$ be a relatively compact domain in $X$.
Assume there exists an open set $Y\subseteq X$ with $\Omega\Subset Y$ such that:
\begin{enumerate}
  \item[$(a)$] There exists a $\smoo^2$-smooth strongly plurisubharmonic function $\psi: Y\to \R$, and
  \item[$(b)$] $\hhull{\Omega}{Y}$ is compact.
\end{enumerate}
Then, $\Omega$ is Carath{\'e}odory hyperbolic and ${\rm top}(\Omega) = {\rm top}(C_{\Omega})$.
\end{theorem}

\begin{remark}\label{Rm: holo_embedd}
Note that it has \textbf{not} been assumed in Theorem~\ref{T: general} that $X$ admits a holomorphic
embedding into $\C^N$ for some $N\geq \dim_{\C}(X)$. We mention this because when $X$ embeds
holomorphically into some $\C^N$, the conditions $(a)$ and $(b)$ are unnecessary for the
conclusion of Theorem~\ref{T: general} (we will clarify this in Section~\ref{S: ana_preli}). 
Secondly: note
that the result that any \emph{bounded } $\Omega\varsubsetneq \C^n$ is Carath{\'e}odory hyperbolic
and ${\rm top}(\Omega) = {\rm top}(C_{\Omega})$ is subsumed by Theorem~\ref{T: general} as a special
case; just take $X=Y=\Cn$ and let $\psi(z) := \|z\|^2$.
\end{remark}

The question arises whether both the conditions stated in Theorem~\ref{T: general} are really needed.
We will show in Section~\ref{S: examples} that if either of the conditions $(a)$ or $(b)$
is omitted, then $\Omega$ need not even be Carath{\'e}odory hyperbolic. One may also 
ask whether pairs $(X, \Omega)$ satisfying the conditions of Theorem~\ref{T: general} exist in 
abundance\,---\,understanding, of course, that, in order not to trivialize this question, $\Omega$ must \textbf{not}
simply lie in some chart in the complex structure of $X$. We answer this through Example~\ref{Ex: triples}.
\smallskip

Our next two results share the following theme: given a  complex manifold or analytic space $X$
satisfying ${\rm top}(X)={\rm top}(C_X)$, identifying certain natural classes of complex manifolds
or analytic spaces $Y$ derived from the given $X$ such that $Y$ inherits the above property.

\begin{theorem}\label{T: top_eq_rs}
Let $X$ be an open Riemann surface such that $X$ is Carath{\' e}odory hyperbolic and $H_1(X;\Z)$ is finitely 
generated. Let ${\rm Sym}^n(X)$ be the $n$-fold symmetric product of $X$. Then ${\rm Sym}^n(X)$ is Carath{\'e}odory hyperbolic and
${\rm top}({\rm Sym}^n(X))={\rm top}(C_{{\rm Sym}^n(X)})$.
\end{theorem}

\begin{remark}
The condition on $H_1(X;\Z)$ ensures that ${\rm top}(X)={\rm top}(C_X)$, which follows from a result by Stout~\cite{stout:bhffrs65}. This will become clear in Section~\ref{S: proof_sym_rs}.    
\end{remark}
Our next theorem is in keeping with above theme. However, techniques needed to prove parts~$(1)$ and~$(2)$
of Theorem~\ref{T: cara_covering} below can be used to deduce more properties of $C_Y$, which explains parts~$(3)$
and~$(4)$. However, before stating our next theorem, we need a pair of definitions.

\begin{definition}
  Let $X$ be a Carath{\' e}odory hyperbolic analytic space. Then:
\begin{itemize}
   \item[$(1)$] $X$ is said to be \textit{$C_X$-finitely compact} if for each $x\in X$ and $r>0$ the 
  Carath{\'e}odory ball $\dball{C}{}{X}(x,r)$ is relatively compact with 
  respect to ${\rm top}(X)$ inside $X$, and
  \item[$(2)$] $X$ is said to be \textit{$C_X$-complete} if every $C_X$-Cauchy sequence $(x_n)_{n\geq 
  1}\subset X$ converges with respect to ${\rm top}(X)$ to a point $x\in X$.
\end{itemize}   
\end{definition}

It is well known that for an infinitely-sheeted holomorphic covering map $p: X \to Y$ between two analytic spaces, the
Carath{\'e}odory hyperbolicity of $X$ may not imply the Carath{\'e}odory hyperbolicity of $Y$. Thus, we assume that
$p$ is a finite holomorphic covering map in the following theorem.
\begin{theorem}\label{T: cara_covering} 
Let $X$ and $Y$ be analytic spaces and $p: X \to Y$ be a finite holomorphic covering map. Then, the following assertions hold:
\begin{enumerate}
\item[$(1)$] If $X$ is Carath{\'e}odory hyperbolic, then $Y$ is Carath{\'e}odory hyperbolic.
\item[$(2)$] If ${\rm top}(X)={\rm top}(C_X)$, then ${\rm top}(Y)={\rm top}(C_Y)$.
\item[$(3)$] If $X$ is $C_X$-finitely compact, then $Y$ is $C_Y$-finitely compact.
\item[$(4)$] If $X$ is $C_X$-complete, then $Y$ is $C_Y$-complete.
\end{enumerate}
\end{theorem}

\begin{remark}\label{Rm: finite_cover}
We must clarify that in the above theorem a holomorphic map $p: X \to Y$ between complex spaces is said to be a
\textit{holomorphic covering} if, for each $y\in Y$, there exists a neighbourhood
$U$ of $y$ such that $p^{-1}(U)=\bigsqcup_{\alpha \in\mathscr{I}} V_{\alpha}$ and the restriction $p|_{V_{\alpha}}: V_{\alpha}\to U$ is  biholomorphic for each
$\alpha \in \mathscr{I}$. We must explicitly assume this local condition because a bijective
holomorphic map between two analytic spaces need not be biholomorphic. However, in Theorem~\ref{T: cara_covering},
if $X$ and $Y$ are complex manifolds, then the latter local condition is redundant; a holomorphic map that is a
(topological) covering map is automatically a holomorphic covering in the above sense.
\end{remark}
\smallskip

\section{Analytical preliminaries}\label{S: ana_preli}
In this section, we present a  couple of analytical lemmas that are vital to our proofs.
But first, we present some notation and conventions that are important to this section and
will occur frequently in later sections. 
\smallskip

\subsection{Frequently occurring notation and conventions}\label{SS: nota_conv}
In the following list, it is understood that $X$ is Carath{\'e}odory hyperbolic.
\begin{enumerate}  
  \item[$(1)$] We will write
  \[
  x_n \overset{X}{\longrightarrow} x \quad \text{and} \quad x_n \overset{C_X}{\longrightarrow} x
  \]
  to indicate the convergence of a sequence $(x_n)_{n\geq 1} \subset X$ with respect to ${\rm top}(X)$ and ${\rm top}(C_X)$, respectively. 
  \item[$(2)$] For $x\in X$ and $r>0$, $\dball{C}{}{X}(x, r)$ denotes the metric ball  
  \[
    \dball{C}{}{X}(x, r):=\{y\in X: C_X(x, y)<r\}.
  \]
  \item[$(3)$] Given a point $x \in \C^n$ and $r>0$, $B^n(x,r)$ denotes the open Euclidean ball
  in $\C^n$ with radius $r$ and centre $x$.
  \item[$(4)$] In what follows, if $S \subset X$, then $S^{\mathrm{o}}$ will denote the interior
  of $S$ with respect to ${\rm top}(X)$. More generally, if a topological condition is ascribed to $S$ without any further qualification, this condition will be understood to hold with respect to ${\rm top}(X)$. For example, if $U, V\subset X$ are open sets  with respect to ${\rm top}(X)$,
  then the notation $U\Subset V$ means that $\overline{U}\subset V$, where the closure is with
  respect to  ${\rm top}(X)$.
  \item[$(5)$] $\|\bcdot\|$ denotes the Euclidean norm on $\C^n$. 
\end{enumerate}

\subsection{Analytical lemmas}
In this section we state and prove the lemmas alluded to above.

\begin{lemma}\label{L: final_lemma}
Let $X$ be a complex manifold and $\Omega \Subset X$ be a relatively compact domain. If there exists a 
domain $\wt{\Omega}$ such that $\Omega \Subset \wt{\Omega}$ and $\wt{\Omega}$ is 
$C_{\wt{\Omega}}$-hyperbolic, then ${\rm top}(C_{\Omega})={\rm top}({\Omega})$.
\end{lemma}

\begin{proof}
As the inclusion $\Omega\hookrightarrow \wt{\Omega}$ is holomorphic and as $\wt{\Omega}$ is
Carath{\'e}odory hyperbolic, so is $\Omega$.
We now need to show that ${\rm top}(C_{\Omega})={\rm top}(\Omega)$. Assume
this is false. To get a contradiction, we will
use \cite[Lemma~2.1]{dolai:rrsc25}. By assumption and by \cite[Lemma~2.1]{dolai:rrsc25},
there exists a compact set $K \varsubsetneq \Omega$
with $K^\mathrm{o} \neq \emptyset$ and a point $z\in K^{\mathrm{o}}$ such that there exists a point $z_n \in 
B_{C_{\Omega}}(z, 1/n)\cap (\Omega\setminus K)$ for each $n\in \Z_+$; this implies that $z_n 
\overset{C_\Omega}{\longrightarrow} z$. As $\Omega \Subset X$, we may assume, passing to a subsequence
if needed, that $z_n \overset{X}{\longrightarrow} z_0 
\in \overline{\Omega \setminus K}$. As $\Omega \Subset \wt{\Omega}$ and $C_{\wt\Omega} \leq C_\Omega$, we have $z_n 
\overset{C_{\wt\Omega}}{\longrightarrow} z$, and $z_n \overset{\wt \Omega}{\longrightarrow} z_0$.
The continuity of $C_{\wt\Omega}(z_0,\bcdot)$ implies $z_n 
\overset{C_{\wt \Omega}}{\longrightarrow} z_0$. Then, by Carath{\'e}odory hyperbolicity of $\wt\Omega$,
we have $z=z_0$, which contradicts that $z_0\notin K^{\mathrm{o}}$.    
\end{proof}

Let $X$ and $\Omega$ be as in Lemma~\ref{L: final_lemma}.
Assume that there exists an $N\in \Z_+$ and a holomorphic embedding $\Phi: X \hookrightarrow \C^N$.
So, $x \neq y \in \Omega$ implies $\Phi(x)\neq \Phi(y)$. There exists an $f\in 
\mathcal{O}(\C^N)$ such that $f(\Phi(x))\neq f(\Phi(y))$. The compactness of $\overline{\Omega}$
implies that $(f\circ\Phi)|_{{\Omega}}$ is a bounded holomorphic function on $\Omega$ that separates points.
Hence, $\Omega$ is Carath{\'e}odory hyperbolic. As $\Omega\Subset X$ was an arbitrary relatively
compact domain, by the same argument, any relatively compact domain $\wt{\Omega}$ such that
$\Omega\Subset \wt{\Omega} \Subset X$ is Carath{\'e}odory hyperbolic. Then,
Lemma~\ref{L: final_lemma} implies
${\rm top}(\Omega)={\rm top}(C_{\Omega})$. This clarifies the Remark~\ref{Rm: holo_embedd}.

In this work, we assume that readers are as familiar with analytic spaces as they are with
complex manifolds. For the definition and an intoduction to analytic spaces, we refer the reader to
\cite[Chapter~V, Section~A]{gunningRossi:afscv65}.

\begin{lemma}\label{L: cara_hyp_embedd}
Let $X$ be an analytic space and $\Omega$ be a domain in $X$. Then, the 
following are equivalent:
\begin{enumerate}
\item[$(1)$]For any $z\in
\Omega$ and any open neighbourhood $U_z \varsubsetneq \Omega$ of $z$, there exists a neighbourhood $V_z$ of $z$, 
$V_z\Subset U_z$, such that   
\[
C_\Omega(\overline{V}_z, \Omega \setminus U_z):=\inf \{C_\Omega(x, y): x\in \overline{V}_z, y\in \Omega \setminus U_z\}>0.
\]
\item[$(2)$] $\Omega$ is Carath{\'e}odory hyperbolic and ${\rm top}(\Omega)=
{\rm top}(C_{\Omega})$.
\end{enumerate}
\end{lemma}

\begin{proof}
First assume $(1)$. Consider $z,w\in \Omega$, $z\neq w$. By considering a neighbourhood
$U_z$ of $z$ such that $w\notin U_z$, it is immediate that $C_{\Omega}(z,w)>0$. Thus,
$\Omega$ is Carath{\'e}odory hyperbolic.
We will now show that our hypothesis implies the condition~{$(1)$} of~\cite[Lemma~2.1]{dolai:rrsc25}. To this end, let 
$K\subset \Omega$ be compact with $K^{\mathrm o}\neq \emptyset$, and fix $z\in K^{\mathrm o}$. Now 
take $U_z=K^{\mathrm o} \varsubsetneq \Omega$. By our hypothesis, there exists a neighbourhood
$V_z$ of $z$, $V_z\Subset U_z$, such that 
\[
C_{\Omega}(\overline{V}_z, \Omega \setminus K^{\mathrm o})>0.
\]
Let $r:=C_{\Omega}(\overline{V}_z, \Omega \setminus K^{\mathrm o})$. This implies {$B_{C_\Omega}(z, r/2)\subset K^{\mathrm o}$}.
To see this, assume there exists $y\in B_{C_{\Omega}}(z, r/2)$ and $y \notin K^{\mathrm o}$, i.e., $y\in \Omega \setminus 
K^{\mathrm o}$. Therefore, we have $z\in {\overline V}_z$, $y\in \Omega\setminus K^{\mathrm o}$ and $C_\Omega(z, y)
<r/2<r$. This contradicts the fact that $C_{\Omega}(\overline{V}_z, \Omega \setminus K^{\mathrm o})=r$.
We thus get precisely the condition~{(1)} of~\cite[Lemma~2.1]{dolai:rrsc25} implying that ${\rm top}(\Omega)={\rm top}(C_{\Omega})$.
\smallskip

Now assume~{$(2)$}. Fix any $z\in \Omega$ and let $U_z\varsubsetneq \Omega$ be
any neighbourhood of $z$. Let $V_z$ be a neighbourhood of $z$ such that $V_z \Subset U_z$. We can take $V_z$
to be relatively compact. As ${\rm top}(\Omega)={\rm top}(C_{\Omega})$, $\overline{V}_z$ is compact and
$\Omega \setminus U_z$ is closed with respect to ${\rm top}(C_\Omega)$,
and $\overline{V}_z\cap (\Omega \setminus U_z)=\emptyset$. Hence the $C_\Omega$-distance
between $\overline{V}_z$ and $\Omega \setminus U_z$ is positive. As $z$ and $U_z$ were
arbitrarily chosen, we have~{$(1)$}.
\end{proof}
\smallskip

\section{Geometric preliminaries}\label{S: geom_preli}

First we will discuss the $n$-fold symmetric product of a Riemann surface. We will be brief here; for a detailed 
discussion see~\cite[Appendix V]{whitney:cav72}. Let $X$ be a Riemann surface. Now consider the group $S_n$\,---\,
the permutation group on $\{1, 2,\dots,n\}$, and the group action of $S_n$ on $X^n$ given by
\begin{equation}\label{E: action}
\sigma\bcdot(x_1,\dots,x_n):=\left(x_{\sigma(1)},\dots,x_{\sigma{(n)}}\right).
\end{equation}
The \textit{$n$-fold symmetric product} of $X$, denoted by ${\rm Sym}^n (X)$, is the orbit space of the $S_n$ 
action on $X^n$ defined in~\eqref{E: action}. Let $\pi_{Sym}:X^n \to {\rm Sym}^n(X)$ be the map defined by
\[
\pi_{Sym}(x_1,\dots,x_n):=\langle x_1,\dots,x_n\rangle
\]
where $\langle x_1,\dots,x_n\rangle$ is the equivalence class of $(x_1,\dots,x_n)$. For a Riemann surface $X$,
${\rm Sym}^n(X)$ is a complex manifold. The holomorphic structure on ${\rm Sym}^n(X)$ is 
induced by the holomorphic structure of $X$; see~\cite[Section~2]{bbdj:phmsprs18}. Then, the 
map $\pi_{Sym}:X^n \to {\rm Sym}^n(X)$ is a proper holomorphic map.
\smallskip

When $X=\D$, then ${\rm Sym}^n(\D)$ has a canonical realization in $\Cn$; see~\cite{edzownek:gsp05}. This
requires some notation. 
In what follows, we will denote the elementary symmetric polynomial of degree $j$ in $n$ indeterminates by
$\sigma_j$, $j=1,\dots,n$. Let $\pi^{(n)}: \Cn \to \Cn$ be defined by 
\begin{equation}\label{E: permutation_Cn}
\pi^{(n)}(z_1,\dots,z_n):=\left(\sigma_1(z_1,\dots,z_n),\dots,\sigma_n(z_1,\dots,z_n)\right) \quad \forall (z_1,\dots,z_n)\in \Cn.
\end{equation}
Note that the map $\pi^{(n)}$ is a proper holomorphic map on $\Cn$ and $(\pi^{(n)})^{-1}(\pi^{(n)}(\D^n))=\D^n$.
It can be shown that ${\rm Sym}^n(\D)$ is biholomorphic to $\pi^{(n)}(\D^n)$.
To see this, consider the map $\Psi_n: {\rm Sym}^n(\D) \to \Cn$ given by 
\begin{equation}\label{E: sym_prod_as_dom}
\Psi_n(\langle x_1,\dots,x_n \rangle):=\left(\sigma_1(x_1,\dots,x_n),\dots,\sigma_n(x_1,\dots,x_n)\right) \quad \forall \langle 
x_1,\dots,x_n\rangle \in {\rm Sym}^n(\D).
\end{equation}
Observe that while $\langle x_1,\dots,x_n \rangle$ has, in general, more than one
representative in $\D^n$, $\Psi_n$ is well-defined.
It is easy to show that $\Psi_n$ is biholomorphic onto its image; we shall skip the details.
Hence $\pi^{(n)}(\D^n)=\Psi_n\left({\rm Sym}^n(\D)\right)$ and therefore $\Psi_n\left({\rm Sym}^n(\D)\right)$
is a domain in $\C^n$; this domain is
called the \textit{symmetrized polydisc} and
is denoted by $\G_n$.
\smallskip

We will now state the following technical, but elementary, lemma. We will use this lemma
several times in the proof of Theorem~\ref{T: cara_covering}.
\begin{lemma}\label{L: sym_prod}
Let $X$ and $Y$ be complex analytic spaces, and let $p: X \to Y$ be a $d$-sheeted holomorphic covering map. Let $x$
and $y$ be distinct points in $Y$ and write $p^{-1}\{x\}=\{\wt{x}_1,\dots,\wt{x}_d\}$. Fix $\wt y \in p^{-1}\{y\}$. Suppose 
there exist holomorphic functions $f_i:X\to \D$ and $r>0$ such that
\[
f_i(\wt{x}_i)=0 \ \text{and} \ f_i(\wt y)>r \ \text{for all} \ i=1,\dots,d.
\]
Write $f:=\prod_{i=1}^d f_i$ and define $F: Y \to \G_d$ by
\[
F(z):=\big(\sigma_1(f(\wt{z}_1),\dots,f(\wt{z}_d)),\dots,\sigma_d(f(\wt{z}_1),\dots,f(\wt{z}_d))\big) \quad \forall z\in Y,
\]
where $p^{-1}\{z\}=\{\wt{z}_1,\dots,\wt{z}_d\}$. Then:
\begin{enumerate}
\item[$(1)$] $F\in \mathcal{O}(Y, \G_d)$.
\item[$(2)$] With $\pi^{(d)}$ as defined in~\eqref{E: permutation_Cn}, we have $(\pi^{(d)})^{-1} \{F(y)\}\subset
\{w\in \D^d: \lVert w\rVert>r^d\}$.
\item[$(3)$] $F(y)\neq 0$.
\end{enumerate}
\end{lemma}

\begin{proof} Let $z_0\in Y$ and $V$ be an evenly covered neighbourhood of $z_0$. Write $p^{-1}(V):=\bigsqcup_{i=1}^dV_i$. Note that $p|_{V_i}:V_i \to V$ is biholomorphic for each $i=1,\dots,d$. So, $g_i:=f\circ(p|_{V_i})^{-1}: V \to \D$ is a
holomorphic function for all $i=1,\dots,d$. As
\[
\sigma_j(f(\wt{z}_1),\dots,f(\wt{z}_d))=\sigma_j(g_1(z),\dots,g_d(z)) \quad \forall z\in V,
\]
$\sigma_j$ is holomorphic on $V$, $j=1,\dots,d$. Thus, $F$ is holomorphic on $V$. This establishes~{(1)}. 
\smallskip

Now consider the auxiliary polynomial
\begin{equation}\label{E:aux_poly}
P_y(t)=t^d+\sum_{j=1}^d (-1)^j \sigma_j(f(\wt{y}_1),\dots,f(\wt{y}_d))t^{d-j}
\end{equation}
where $p^{-1}\{y\}=\{\wt{y}_1,\dots,\wt{y}_d\}$. The zeros of the polynomial $P_y$ are $f(\wt{y}_1),\dots,f(\wt{y}_d)$
(not necessarily distinct).
As $F(y)\in \G_d$, from the discussion earlier in this section, we have $(\pi^{(d)})^{-1}\{F(y)\}\subset \D^d$. Now choose an element
$\alpha=(\alpha_1,\dots,\alpha_d)\in (\pi^{(d)})^{-1}\{F(y)\}$. Then,
\[
\langle \alpha_1,\dots,\alpha_d\rangle=\langle f(\wt{y}_1),\dots,f(\wt{y}_d)\rangle.
\]
Observe that by hypothesis $f(\wt{y})>r^d$. As $\wt{y}\in p^{-1}\{y\}$, $f(\wt{y})$ is one of the zeros of
$P_y$. Thus, there exists $k$, $1\leq k \leq d$, such that $\alpha_k=f(\wt{y})>r^d$.
Hence $\lVert \alpha \rVert >r^d$, as $\alpha$ was an arbitrary element of $(\pi^{(d)})^{-1}\{F(y)\}$,
this finishes the proof of~{(2)}. 
\smallskip

Finally, to prove~{(3)}, observe that, the $j$-th component of $F(y)$ is the coefficient of $t^{d-j}$ up to a sign, $j=1,\dots,d$,
in the polynomial
$P_y$. Thus, $F(y)=0$ if and only if all zeros of the polynomial $P_y$ are $0$. But from the hypothesis, we
have $f(\wt{y})>0$. Therefore, at least one root of the equation $P_y(t)=0$ is non-zero. Hence $F(y)\neq 0$.
\end{proof}

We will now state a result that will be needed in the proof of Theorem~\ref{T: top_eq_rs}.

\begin{result}[{\cite[Theorem~8.1]{stout:bhffrs65}}]\label{R: rs_embedding}
Let $X$ be an open Riemann surface such that $H_1(X;\Z)$ is finitely generated. Then, there exist
a compact Riemann surface $R$ and a holomorphic embedding $\psi: X\hookrightarrow R$ such that $R\setminus \psi(X)$ consists of at 
most finitely many pairwise disjoint closed discs that have real-analytic boundaries together
with at most finitely many additional points.
\end{result}
\smallskip

\section{Preliminaries on strongly plurisubharmonic functions and strongly pseudoconvex domains}
\label{S: spsh_spcx}
This section is devoted to definitions and results that will be needed to construct the examples
referred to in Section~\ref{S: intro}. 

\begin{definition}\label{D: spsh}
Let $X$ be a complex manifold with $\dim_\C(X)=n$ and $\Omega \subset X$ be a domain. Let $\varphi \in
\mathcal{C}^2(\Omega;\R)$ and $a\in \Omega$. The \textit{Levi form of $\varphi$ at $a$} is a function
$\Lev(\varphi)_a: T_a^{(1,0)}\Omega\to \R$ with
\[
  \Lev(\varphi)_a(w) := \Lev(\varphi)(a,w):= \left.\bdy\overline{\bdy}\varphi\right|_{a}(w, \overline{w}) 
\]  
A function $\varphi\in \mathcal{C}^2(\Omega;\R)$ is said to be \textit{strongly plurisubharmonic}
if $\Lev(\varphi)(a,w)>0$ for each $w\in (T_a^{(1,0)}\Omega)\setminus \{0\}$ and for each
$a\in \Omega$.
\end{definition}

\begin{definition}\label{D: spcx}
Let $X$ be a complex manifold with $\dim_\C(X)=n$ and let $\Omega\Subset X$ be a relatively compact domain in 
$X$. $\Omega$ is said to be \textit{strongly pseudoconvex} if for each point $x_0\in \bdy\Omega$, there exist a 
neighbourhood $U\subset X$ of $x_0$ and a function $\varphi\in\mathcal{C}^2(U; \R)$ that is strongly
plurisubharmonic such that $\Omega\cap U=\{z \in U: \varphi(z)<0\}$. 
\end{definition}

\begin{remark}
For $X$ and $\Omega$ as in the above definition, the condition for strong pseudoconvexity
of $\Omega$ stated is weaker than the
condition that one is familiar with in the context of domains in $\Cn$. The condition stated in
Definition~\ref{D: spcx} suffices to extend a host of function-theoretic results known for
domains in $\Cn$ to the setting of complex manifolds and analytic spaces. Furthermore, the notion
of strong pseudoconvexity featured in the results that we will need is the one given by
Definition~\ref{D: spcx}.
\end{remark}

\begin{definition}\label{D: hhull}
Let $X$ be a complex manifold and $M\subset X$. The \textit{holomorphically convex hull} of $M$,
denoted by $\wht{M}_{\mathcal{O}(X)}$, is defined as
\[
\wht{M}_{\mathcal{O}(X)}:=\{z\in X: |f(z)|\leq \sup_{w\in M}|f(w)| \ \text{for all} \ f \in \mathcal{O}(X)\}.
\]
The manifold $X$ is said to be \textit{holomorphically convex} 
if, for every compact set $K\subset X$, the holomorphically convex hull $\wht{K}_{\mathcal{O}(X)}$ is compact.
\end{definition}

We will now state a few results due to Grauert~\cite{grauert:umeam62}. These will be needed in the discussion
of Example~\ref{Ex: a_fl_b_tr}. 

\begin{result}[{\cite[Satz~3]{grauert:umeam62}}]\label{R: spcx_impls_hhull}
Let $X$ be a complex manifold and $\Omega\Subset X$ be a relatively compact domain. If $\Omega$ is strongly 
pseudoconvex, then $\Omega$ is holomorphically convex.
\end{result}

\begin{definition} [paraphrasing {\cite[Definition~3]{grauert:umeam62}}]\label{D: exceptional}
A compact analytic subset having no isolated points, say $A$, in a complex manifold $X$ is called \textit{exceptional} 
if there exist a complex manifold $Y$ and a proper holomorphic map $\pi: X \to Y$ such that $\pi$ maps $A$ 
onto a discrete set $D\subset Y$ and maps $X\setminus A$ biholomorphically onto $Y\setminus D$. 
Furthermore, for every neighbourhood $U $ of $D$ and for every function $g\in \mathcal{O}(V)$, 
where $V = \pi^{-1}(U)$, there exists a function $f\in \mathcal{O}(U)$ such that $g = f \circ \pi|_V$.
\end{definition}

We will now discuss the blowup of a complex manifold at a point to give an example of an exceptional set in a complex 
manifold. This discussion will also be needed in the 
Example~\ref{Ex: a_fl_b_tr}. We will be very brief here, since this is a widely known construction; for details 
see~\cite[Chapter~3, Page~84]{lee:icm24}. Let $X$ be a complex manifold with 
$\dim_\C(X)=n$, $n\geq 2$ and let $p\in X$. The \textit{blowup} of $X$ at $p$ is a complex manifold $\wt{X}$ 
together with a surjective map $\pi: \wt{X}\to X$. As a set, $\wt{X}$ is the disjoint union of $X\setminus
\{p\}$ with $\cp^{n-1}$. Write $E:=\cp^{n-1}\subset \wt{X}$ and $\pi: \wt{X}\to X$ defined as follows:
\[
  \pi(z)=\begin{cases}
          z, & \text{if} \quad z\in \wt{X}\setminus E,\\
          p, & \text{if} \quad z\in E.
  \end{cases}
\]
The map $\pi$ is called the \textit{blowdown map}. There is a unique complex structure on $\wt{X}$ such that the map 
$\pi:\wt{X}\to X$ is a holomorphic map, see~\cite[Proposition~3.34]{lee:icm24}. We denote
${\rm Bl}_p(X):=\wt{X}$. Thus, $E=\pi^{-1}\{p\} \subset \wt{X}$,
and $\pi: \wt{X}\to X$ is a proper holomorphic map with $\pi|_{\wt X \setminus E}: \wt{X}\setminus E \to X 
\setminus \{p\}$ a biholomorphism. Let $U\subset X$ be a neighbourhood of $p$, and $V=\pi^{-1}(U)$. By 
the Hartogs Extension Theorem and the Identity Theorem, we get that for each $g\in \mathcal{O}(V)$, there exists $f\in 
\mathcal{O}(U)$ such that $g=f\circ\pi|_V$. Hence $E\subset \wt{X}$ is an exceptional set in the sense of Definition~\ref{D: exceptional}.
\smallskip

We now state a result from \cite{grauert:umeam62}. In the following result, an analytic set $A\subset X$ is \textit{nowhere discrete} if
$A$ has no isolated points.
\begin{result} [paraphrasing {\cite[Satz~5]{grauert:umeam62}}]\label{R: spcx_nbd_excp}
Let $X$ be a complex manifold and $A \subset X$ a nowhere discrete, compact analytic set. If $A$ is 
exceptional, then there exists a neighborhood $U$ of $A$, $U\Subset X$, that is strongly pseudoconvex.
\end{result}

For the discussion of Example~\ref{Ex: a_tr_b_fl} we need the following definitions and results:

\begin{definition}\label{D: totally_real}
Let $X$ be a complex manifold. Let $J: TX \to TX$ be the complex
structure on $X$, i.e., $J$ is a real endomorphism of the tangent bundle $TX$ satisfying $J^2=-Id$. Let $S$ be a real
submanifold of class $\mathcal{C}^1$ in $X$ and let $p\in S$. The submanifold $S$ is said to be \textit{totally real at $p\in S$} if
\[
T_pS \cap J(T_pS) = \{0\}.
\]
A point $p\in S$ at which $S$ is not totally real is called a \textit{complex point} of $S$.
\end{definition}

\begin{result} [{\cite[Proposition~1.3]{frostneric:csaspfhf15}}]\label{R: spsh_nbd_rel_submfd}
Let $S$ be a real submanifold of class $\mathcal{C}^1$ embedded in a complex manifold $X$. If $S$ has only 
isolated complex points, then there exist an open neighborhood $U$ of $S$ in $X$ and $\varphi \in \mathcal{C}^2(U; \R)$ that is 
strongly plurisubharmonic.
\end{result}

The next result is due to Nemirovski{\u{\i}}~\cite{nemirovski:cadtcs99}. We state here a version of it that we will use.
\begin{result} [{\cite[Theorem~1.2]{frostneric:csaspfhf15}}]\label{R: const_holo}
If $S$ is closed oriented real surface of genus $g \leq2$, smoothly embedded in the projective plane 
$\cp^2$ with $0\neq [S] \in H_2(\cp^2;\Z)$, then every holomorphic function in an open connected 
neighborhood of $S$ is constant. This holds in particular for any smoothly embedded homologically 
nontrivial 2-sphere in $\cp^2$.
\end{result}
\smallskip

\section{Examples}\label{S: examples}

This section is devoted to presenting all the examples alluded to in Section~\ref{S: intro}.
Throughout this section, the phrases Condition~$(a)$ and Condition~$(b)$ will refer to the
conditions~$(a)$ and~$(b)$ in the hypothesis of Theorem~\ref{T: general}.

\begin{example}\label{Ex: a_tr_b_fl}
An example of a triple $(X,Y,\Omega)$, where $X$ is a complex manifold, $\Omega\Subset X$ is a domain
and $Y$ is an open subset of $X$ with $\Omega\Subset Y$ for which Condition~$(a)$ holds true,
Condition~$(b)$ fails, and $\Omega$ is not even Carath{\'e}odory hyperbolic.
\end{example}

\noindent{Let $X=\cp^2$ and consider an embedding $\cp^1 \hookrightarrow \cp^2$ as a projective line in $\cp^2$. Let $S$ be a 
small perturbation
of the embedded $\cp^1$ as described in~\cite[proof of Theorem~1.1]{frostneric:csaspfhf15} such that $S$ has exactly 3 complex 
points. So, $S$ is an oriented closed real 2-surface, smoothly embedded in $\cp^2$ with $0\neq [S]\in H_2(\cp^2; 
\Z)$. By Result~\ref{R: spsh_nbd_rel_submfd}, there exist a neighbourhood $Y\subset \cp^2$ of $S$ and 
$\varphi \in \mathcal{C}^2(Y;\R)$ that is strongly plurisubharmonic. Now take $\Omega$ be another 
neighbourhood of $S$ such that $S\subset\Omega\Subset Y$. So, Condition~$(a)$ of Theorem~\ref{T: general} 
holds true. Now consider any $g\in \mathcal{O}(Y)$. By Result~\ref{R: const_holo} we have that $g$ is constant. So,
$\hhull{\Omega}{Y}=Y$, which is not compact. Thus Condition~$(b)$ of Theorem~\ref{T: general} fails.}
\smallskip

As $\Omega$ is also a neighbourhood of $S$, again by Result~\ref{R: const_holo}, we have that every holomorphic 
function $f\in \mathcal{O}(\Omega)$ is constant. Hence $\Omega $ is not Carath{\'e}odory hyperbolic.
\hfill $\btl$
\smallskip

\begin{example}\label{Ex: a_fl_b_tr}
An example of a triple $(X,Y,\Omega)$, where $X$ is a complex manifold, $\Omega\Subset X$ is a domain
and $Y$ is an open subset of $X$ with $\Omega\Subset Y$ for which Condition~$(b)$ holds true,
Condition~$(a)$ fails, and $\Omega$ is not even Carath{\'e}odory hyperbolic.
\end{example}

\noindent{Consider the blowup of $\C^n$ at $0$, $n\geq 2$. Let $X:={\rm Bl}_0(\C^n)$ and $\pi: X\to \C^n$ be 
the blowdown map as discussed after Definition~\ref{D: exceptional}. Let $E:=\pi^{-1}\{0\}$. By Result~\ref{R: 
spcx_nbd_excp}, there exists a strongly pseudoconvex domain containing $E$. We will take this as the domain 
$Y$. Consider a domain $\Omega$ such that $E \subset \Omega \Subset Y$. Now, $Y$ cannot admit any
strongly plurisubharmonic function since $E\subset \Omega$ and $E$ is a compact analytic set with
positive dimension. Hence Condition~$(a)$ of
Theorem~\ref{T: general} fails. Now, by 
Result~\ref{R: spcx_impls_hhull} applied to $Y\Subset X$, $Y$ is holomorphically convex. As 
$\overline{\Omega}\subset Y$ is compact, this implies that $\hhull{\Omega}{Y} \subset Y$ is compact. So, 
Condition~$(b)$ of Theorem~\ref{T: general} holds true.}%
\smallskip

Now assume $f\in \mathcal{O}(\Omega)$, and consider the holomorphic function $f|_E$ on $E$. As $E\cong \cp^{n-
1}$ is a compact and connected analytic set of $\Omega$ with $\dim_\C(E)=n-1$, by the Maximum Modulus Theorem, 
$f|_E$ is constant. If we consider two distinct points $x \neq y \in E$, it follows that $C_\Omega(x,y)=0$, as $f 
\in\mathcal{O}(\Omega)$ was arbitrary. Thus, $\Omega$ is not Carath{\'e}odory hyperbolic.
\hfill $\btl$
\smallskip

The last example of this section pertains to the statement made in Section~\ref{S: intro}
about the abundance of the objects $(X,\Omega)$ that satisfy all the conditions in
Theorem~\ref{T: general}.

\begin{example}\label{Ex: triples}
A family of examples of triples $(X,Y,\Omega)$, where $X$ is a complex manifold, $\Omega\Subset X$ is
a domain and $Y$ is an open subset of $X$ with $\Omega\Subset Y$ for which Conditions~$(a)$
and~$(b)$ hold true and such that $\Omega$ is not contained in a single chart of the complex structure
on $X$.
\end{example}

\noindent{Consider the complex projective space $\cp^2$. Let $\av\subset \cp^2$ be a projective
algebraic variety given by
\[
 \av:=\{[z_0:z_1:z_2]\in \cp^2: z_0^2+z_1^2+z_2^2=0\}.
\]
Write $G:=\cp^2\setminus \av$. Consider the function $\rho: G\to \R$ defined by
\[
  \rho([z_0:z_1:z_2]):=\frac{\left(\lvert z_0\rvert^2+\lvert z_1\rvert^2+\lvert
  z_2\rvert^2\right)^2}{\left\lvert z_0^2+z_1^2+z_2^2\right\rvert^2}.
\]
To define $X$, let $M$ be some complex manifold of dimension $m$ and $p\in M$ be an arbitrary point,
and let $(U_p, w)$ be a holomorphic coordinate chart of $M$ such that $w(p)=0$ and $w(U_p)\supseteq B^m(0,1)$.
Write $X:=\cp^2\times M$ and $Y:=G\times \{x\in U_p: \lVert w(x)\rVert<1\}$.  
Now define $\psi: Y\to \R$ by
\[\
  \psi ([z_0:z_1:z_2], x):=\rho([z_0:z_1:z_2])+\lVert w(x)\rVert^2.
\]
Choose a number $c>1$ and define $\Omega :=\{([z_0:z_1:z_2], x)\in Y: \psi ([z_0:z_1:z_2],x)<c\}$,
where the appropriate choice of $c>1$ will be clarified later in this discussion.
The connectedness of $\Omega$ will be discussed at the end; first we will
show that the triples $(X, Y, \Omega)$ defined just above satisfy the Conditions~$(a)$
and~$(b)$.}
\smallskip

We claim that $\psi$ is strongly plurisubharmonic on $Y$. To see this, it suffices to
show that $\rho$ is strongly plurisubharmonic on $G$. Consider one of the standard
coordinate charts $(U^0, \phi^0)$ on $\cp^2$: i.e.,
\[
  U^0:=\{[z_0:z_1:z_2]\in \cp^2: z_0\neq 0\}
\]
and $\phi^0: U^0 \to \C^2$ given by $\phi^0([z_0:z_1:z_2]):=(z_1/z_0, z_2/z_0)$. We have
$\rho\circ (\phi^0)^{-1}(\xi_1,\xi_2)=\left( 1+\lvert \xi_1\rvert^2+\lvert
\xi_2\rvert^2\right)^2/\left\lvert 1+\xi_1^2+\xi_2^2\right\rvert^2$ for all
$(\xi_1, \xi_2)\in \C^2\setminus \phi^0(\av\cap U^0)$.
As $1+\xi_1^2+\xi_2^2$ is a non-vanishing holomorphic function on
$\phi^0(G\cap U^0)$, $\log (\lvert 1+\xi_1^2+\xi_2^2 \rvert^2)$ is
a pluriharmonic function therein. Consider the function
$u: \phi^0(G\cap U^0)\to \R$ defined as $u(\xi_1,\xi_2):= \log(1+|\xi_1|^2 + |\xi_2|^2)$.
By elementary computations, we have
\begin{align*}
  \pd{u}{\partial\xi_j\partial\overline{\xi}_j}{2}(\xi_1,\xi_2) &= \frac{1+|\xi_l|^2}{(1+|\xi_1|^2+|\xi_2|^2)^2}, \quad  j=1,2,\, \text{and}\, l\in\{1,2\}\setminus\{j\}, \\
  \pd{u}{\partial\xi_j\partial\overline{\xi}_k}{2}(\xi_1,\xi_2) &= \frac{-\xi_k\overline{\xi}_j}{(1+|\xi_1|^2+|\xi_2|^2)^2},
  \quad j,k=1,2.
\end{align*}
Since the determinant of the complex Hessian of $u$ is at least $1$,
\[
  \Lev(u)(\xi, v)>0 \quad \forall (\xi,v)\in \phi^0(G \cap U^0)\times( \C^2\setminus\{0\}).
\]
Therefore, $\log \rho$ is strongly
plurisubharmonic on $G\cap U^0$. Thus, $\rho $ is strongly
plurisubharomic on $G\cap U^0$. Note that as $\rho$ is symmetric in the indeterminates
$z_0, z_1$ and $z_2$, the above computation suffices to show that $\rho$ is strongly plurisubharmonic on $G$.
By our remarks above, $\psi$ is strongly plurisubharmonic on $Y$. 
\smallskip

By construction, $\rho$ is a strongly plurisubharmonic exhaustion function on $G$. Thus, $G$ is a
Stein manifold \cite[Section~3.4]{grauert:lpiram58}. An approximation theorem needed to prove this
is merely alluded to in \cite{grauert:lpiram58}; that theorem is given in
\cite[Section~4]{docqgra:lprstscm60}. Thus, $Y$ is a Stein manifold. Now, let us fix $c\in(1,2)$. Then, as $\rho\geq1$, $\Omega \Subset Y$.
Due to $Y$ being Stein, $\hhull{\Omega}{Y}$ is compact. Thus, the triples $(X,Y, \Omega)$ satisfy Conditions~$(a)$ and~$(b)$.
\smallskip

We now prove that $\Omega$ is connected. We will abbreviate the expression $\rho([z_0:z_1:z_2])$ to $\rho(z)$.
As $\rho\geq 1$, $\psi\geq 1$. First we show that set $\{z\in G:\rho(z)<c\}$ is connected
for each $c\in (1,2)$. Fix $c\in(1,2)$. We will show that $D^{(0)}:=\{z\in G\cap U^0: \rho(z)<c\}$ is
connected. Note that $D^{(0)}$ is homeomorphic to the set $B^{(0)}:=\{(\xi_1, \xi_2)\in \C^2: (1+\lvert\xi_1\rvert^2+
\lvert \xi_2\rvert^2)^2/\lvert 1+2\xi_1 \xi_2\rvert^2 < c\}$ via the invertible $\C$-linear map $(\xi_1, \xi_2)\longmapsto \left((\xi_1+i\xi_2)/\sqrt2,(\xi_1-i\xi_2)/\sqrt2\right)$. So, it is enough to show that $B^{(0)}$ is connected in $\C^2$.
Define
\[
  \Delta:=\{ (\xi, \overline{\xi}):\xi\in \C\}.
\]
Clearly, $\Delta$ is path-connected and $\Delta \subset B^{(0)}$. For each $a\in \C$, consider the set 
\[
  D_a:=\Big\{(a,\xi)\in \C^2: \frac{\left(1+\lvert a\rvert^2+\lvert\xi\rvert^2\right)^2}{\lvert1+2a\xi\rvert^2}< c\Big\}.
\]
A routine calculation shows that $D_a$ is path-connected and $(a, \overline{a})\in D_a$ for each $a\in \C$.
Now consider $(a_1, b_1), (a_2, b_2)\in B^{(0)}$ such that $a_1 \neq a_2$. Let $\gamma_j $ be a path in $D_{a_j}$ that joins
$(a_j, b_j)$ and $(a_j, \overline{a}_j)$, $j=1, 2$. As $(a_1,\overline{a}_1)$ and $(a_2, \overline{a}_2)$ can be joined by a
path in $\Delta$, the existence of $\gamma_1$ and $\gamma_2$ imply that $B^{(0)}$ is
path-connected.
\smallskip

Similarly, we can define $D^{(1)}$ and $D^{(2)}$ corresponding to the two other standard charts
$(U^1, \phi^1)$ and $(U^2, \phi^2)$, respectively, that together with $(U^0, \phi^0)$ comprise
a holomorphic atlas for $\cp^2$. By mimicking the argument
above, we have that $D^{(1)}$ and $D^{(2)}$ are path-connected. The simplicity of the construction of $\rho$ shows that 
$D^{(0)}\cap D^{(1)}\cap D^{(2)}\neq\emptyset$. Thus, $\{z\in G: \rho(z)<c\}$ is path-connected.
As the set $\{z\in G: \rho(z)<c\}$ is path-connected it suffices to show that any arbitrary point $([z_0:z_1:z_2],x)\in \Omega$ can 
be joined to $([z_0:z_1:z_2],p)(\in \Omega)$ by a path in $\Omega$.
The path $[0,1]\ni t \longmapsto \left([z_0:z_1:z_2], w^{-1}(tw(x)\right)$
achieves this. This proves that $\Omega$ is connected.
\smallskip

Observe that, as $[1:0:0], [0:1:0], [0:0:1]\in \{z\in G: \rho(z)<c\}$, it follows that
$\Omega$ cannot be contained in $U^j\times \{x\in U_p: \|w(x)\|<1\}$ for any $j=0,1,2$. This, of
course, is not enough to establish that there is no coordinate chart belonging to the complex
structure of $X$ (which it inherits from $\cp^2\times M$) that contains $\Omega$. Note, however,
that the set $S := \{[z_0: z_1: z_2]: z_0, z_1, z_2\in \R\}$ is a smooth totally-real embedding
of $\R\mathbb{P}^2$ into $\{z\in G:\rho(z) <c\}$ since $c>1$. Now, if $\Omega$ were to lie in a
single chart of the complex structure on $X$ then, as $X$ is a product, we would deduce that
there exists a smooth totally-real embedding of $\R\mathbb{P}^2$ into $\C^2$, which is impossible;
see, for instance, \cite[Section~3]{nemirovskiSiegel:rcdsLsCC16}. That said, some of the details underlying
the above argument (e.g., showing that the above $S$ is indeed totally-real) are laborious, but
essentially elementary. We shall skip these details as they
are laborious and unrelated to the rest of this work. \hfill$\btl$
\smallskip

We see from the above discussion that, while the ambient manifold does not embed holomorphically
into $\C^N$
for any $N\geq \dim_{\C}(X)$, it contains a Stein neighbourhood of $\overline{\Omega}$. That,
in the class of triples $(X,Y,\Omega)$ presented in Example~\ref{Ex: triples},
$\overline{\Omega}$ turns out to have a Stein neighbourhood is not a coincidience; see
Remark~\ref{Rm: Stein}.
\medskip

\section{The proof of Theorem~\ref{T: top_eq_rs}}\label{S: proof_sym_rs}
Let $X$ be a Riemann surface such that $H_1(X;\Z)$ is finitely generated. Let $R$ be a compact Riemann surface and
$\psi:X\hookrightarrow R$ be an embedding with the properties given by Result~\ref{R:
rs_embedding}. Let us write $Y:=\psi(X)$. As $X$, therefore $Y=\psi(X)$, is Carath{\'e}odory hyperbolic, the 
possibility that $R\setminus Y$ is a finite set is ruled out. Thus, there exists $k\in \Z_+$ such that
\[
  R\setminus Y= \left(\bigsqcup_{i=1}^k \overline{D}_i\right) \cup F 
\]
where $D_i$ is homeomorphic to the unit disc $\D\subset \C$ and $\bdy D_i$ is real-analytic for each 
$i=1,\dots,k$, and $F$ is an at most finite set. Now define 
$Y^*:=Y\cup F=R \setminus(\bigsqcup_{i=1}^k\overline{D}_i) $. Thus, $Y^*$ is an open Riemann surface and
$Y\subset Y^*$. Let us 
write $\wt Y:=R\setminus (\bigsqcup_{i=1}^k\Delta_i)$ where each $\Delta_i$, $i=1,\dots,k$, is a closed topological
disc such that
\[
  \Delta_i \varsubsetneq D_i^{{\mathrm {o}}}, \, i=1,\dots,k.
\]
Therefore, there exists a Riemann surface $\wt Y\Subset R$ such that $Y\Subset \wt Y\Subset R$.
\smallskip

As $\wt Y$ is an open Riemann surface, $\wt Y$ is a Stein manifold. Hence ${\wt{Y}}^n$ is a Stein manifold. Let 
$\pi_{Sym}: \wt{Y}^n \to {\rm Sym}^n(\wt{Y})$ be the map discussed in Section~\ref{S: geom_preli}.
So, $\pi_{Sym}$ is a proper holomorphic map. By~\cite[Theorem~2]{narasimhan:nsstn62}, ${\rm Sym}^n(\wt Y)$ 
is a Stein manifold. 
\smallskip

As $Y\Subset \wt{Y}$, we have ${\rm Sym}^n(Y) \Subset {\rm Sym}^n(\wt{Y})$. So, there exists a domain $W$ such 
that ${\rm Sym}^n(Y) \Subset W\Subset {\rm Sym}^n(\wt{Y})$.  As ${\rm Sym}^n(\wt Y)$ is a Stein
manifold, for each pair of distinct points $x\neq y\in W$ there exists a holomorphic function
$f\in \mathcal{O}\left({\rm Sym}^n(\wt Y)\right)$ such that $f(x) \neq f(y)$. The compactness of
$\overline{W}$ implies that $f|_W$ is a bounded holomorphic function on $W$ and $f|_W(x)\neq
f|_W(y)$. Thus, $W$ is Carath{\'e}odory hyperbolic. Now the proof of the theorem is 
completed by applying Lemma~\ref{L: final_lemma} with $(\Omega, \wt{\Omega})=({\rm Sym}^n(Y), W)$,
and the fact that 
${\rm Sym}^n(Y)$ is biholomorphic to ${\rm Sym}^n(X)$. \hfill $\qed$
\smallskip

\section{The proof of Theorem~\ref{T: general}}
In this section we give the proof of Theorem~\ref{T: general}. First we discuss
some definitions and results due to Grauert~\cite{grauert:lpiram58}, which will be needed in the proof of the theorem.
\begin{definition}\label{D: analytic_polyhedron}
Let $X$ be a complex manifold and $D\subset X$ be a domain. Let $g_i\in \mathcal{O}(D)$, $i=1,\dots,m$,
be finitely many holomorphic functions. Let $U$ be the open subset of $D$ defined by
\[
  U:=\{z\in D: \lvert g_i(z)\rvert <1, i=1,\dots,m\}.
\]
Let $P$ be a connected component of $U$. Then, $P$ is said to be an \textit{analytic polyhedron} if $\overline{P} \subset D$ and $\overline{P}$ is compact.     
\end{definition}

\begin{remark}\label{R: polyhedron_holo_convex}
It is well-known that if in Definition~\ref{D: analytic_polyhedron} the complex manifold $X=\C^n$,
then any analytic polyhedron $P\subset \C^n$ is holomorphically convex. The same argument shows that the
analytic polyhedron $P\subset X$ is holomorphically convex for an arbitrary complex manifold $X$.
\end{remark}

\begin{definition}[{\cite[Section~1]{grauert:lpiram58}}]
Let $X$ be a complex manifold and $D \subset X$ be a domain. $D$ is said to
be \textit{$K$-complete} if, to each point $x_0 \in D$, there exist finitely many
holomorphic functions $f_1,\dots, f_k$ on $D$ such that $x_0$ is an isolated point
of the set
\[
  A=\{x\in D: f_i(x)=f_i(x_0), i=1,\dots,k\}.   
\]  
\end{definition}

\begin{result}[{\cite[Proposition~5]{grauert:lpiram58}}]\label{R: hol_cvx_K_complete}
 Let $D \Subset X$ be a holomorphically convex domain. Then $D$ is $K$-complete
 if and only if $D$ contains no compact analytic subsets of positive dimension.    
\end{result}

The following result can be deduced from~\cite{grauert:chccs55} by Grauert. In stating it, we cite a source that
gives the precise statement that we will need. 

\begin{result}[paraphrasing {\cite[Theorem~2.2.4]{frostneric:smhm17}}]\label{R: equiv_cond_stein}
Let $X$ be a complex manifold. $X$ is a Stein manifold if and only if $X$ is
holomorphically convex and $K$-complete.     
\end{result}

We now present the proof of Theorem~\ref{T: general}. In what follows, we use the
notations and definitions from Section~\ref{S: spsh_spcx}.
\begin{proof}[The proof of Theorem~\ref{T: general}]
Observe that, in view of the discussion right after
Lemma~\ref{L: final_lemma}, $\Omega$ is Carath{\'e}odory hyperbolic and ${\rm top}(\Omega)=
{\rm top}(C_\Omega)$ if $X$ admits a holomorphic embedding into $\C^N$ for some $N\in \Z_+$, regardless of the conditions~{$(a)$} and~{$(b)$}. Thus, it is tacitly understood that the arguments that follow are intended for the case when $X$ cannot be holomorphically embedded
into $\C^N$ for any $N\in \Z_+$\,---\,e.g., when $X$ is a compact complex manifold. 
\smallskip

Recall that $\hhull{\Omega}{Y}$ is compact. Write $L:=\hhull{\Omega}{Y}$. Then, there exists a domain $D$ such
that $L\subset D \Subset Y$ and $\overline{D}$ is compact. Let ${\xi}\in \bdy D$, i.e., ${\xi} \notin L$. So, there
exists $f_{\xi}\in \mathcal{O}(Y)$ such that $\lvert f_{\xi}({\xi})\rvert>\sup_{w\in \overline{\Omega}}\lvert f_{\xi}
(w)\rvert$. By continuity of $f_{\xi}$, there exists a neighbourhood $V_{\xi}$ of ${\xi}$ with $V_{\xi}\subset Y$ such that 
\[
  \lvert f_{\xi}(z)\rvert>\sup_{w\in \overline{\Omega}}\lvert f_{\xi}(w)\rvert>0 \quad \forall z\in V_{\xi},
\]
and such that $\overline{V}_{\xi} \cap L =\emptyset$. Write $a_{\xi}:=\inf_{z\in \overline{V}_{\xi}}\lvert f_{\xi}(z)\rvert$,
then, $L \subset \{z\in D: \lvert f_{\xi}(z)\rvert<a_{\xi}\}. $ As $\bdy D$ is compact,
there exist ${\xi_1,\dots, \xi_m \in \bdy D}$ such that, writing $V_i:=V_{\xi_i}$, $f_i:=f_{\xi_i}$,
and $a_i:=a_{\xi_i}$, $\bdy D\subset \cup _{i=1}^m V_i$
and $L \subset \{z\in D: \lvert f_i(z)\rvert<a_i\}$ for each $i=1,\dots,m$.
Now define $g_i \in \mathcal{O}(Y)$ by $g_i :=f_i/a_i$ for each $i=1,\dots,m$. So,
\[
  U:=\{z\in D: \lvert f_i(z)\rvert <a_i, i=1,\dots,m\}=\{z\in D: \lvert g_i(z)\rvert<1, i=1,\dots,m\}. 
\]
By construction, $\overline{\Omega}\subseteq L \varsubsetneq  U \Subset D$. As $\overline{\Omega}$ is connected,
there is a connected component $P$ of  $U$ such that $\overline{\Omega}\subset P$.
As $U \Subset D$ we have $P \Subset D$ and $\overline{P}$ is compact. 
Thus, $P$ is an analytic polyhedron, and $P$ is holomorphically convex by Remark~\ref{R: polyhedron_holo_convex}.
As $\psi:Y \to \R$ is a $\mathcal{C}^2$-smooth strictly plurisubharmonic function, $Y$ does not
contain any compact analytic subsets of positive dimension; in particular,
$P$ does not contain compact analytic subsets of positive dimension. By Result~\ref{R: hol_cvx_K_complete}, $P$ is $K$-complete.
Thus, $P$ is holomorphically convex and $K$-complete. Hence, $P$
is a Stein manifold by Result~\ref{R: equiv_cond_stein}. Let $\wt{\Omega} \Subset P$ be a domain such that ${\Omega} \Subset \wt{\Omega} \Subset P$.
As $P$ is a Stein manifold, by a similar argument as in the last paragraph of proof of the Theorem~\ref{T: top_eq_rs} we have $\wt{\Omega}$ is Carath{\'e}odory hyperbolic.
The proof of the theorem is now completed by Lemma~\ref{L: final_lemma}. 
\end{proof}

\begin{remark}\label{Rm: Stein}
We see from the above proof that Conditions~$(a)$ and~$(b)$ are sufficient conditions for
$\overline{\Omega}$ to have a Stein neighbourhood (which, by the Stein embedding theorem,
embeds holomorphically in $\C^N$ for some $N$) even though the ambient manifold $X$ need
not embed holomorphically into $\C^N$ for any $N\geq \dim_{\C}(X)$.
\end{remark}
\smallskip

\section{The proof of Theorem~\ref{T: cara_covering}}
In this section we prove Theorem~\ref{T: cara_covering}. But first, we prove the following lemma, which will be
needed to prove~{(4)} of Theorem~\ref{T: cara_covering}. We state it separately to not disrupt the flow of the proof. 

\begin{lemma}\label{L: seq_lemma}
Let $(X, \rho)$ be a metric space and $A_n$, $n\in \Z_+$, be a collection of finite, non-empty subsets of $X$ 
having cardinality $d$ for each $n\in \Z_+$. Assume that for any increasing sequence $(n_k)_{k\geq 1}\subset \Z_+$, there is
no Cauchy sequence $(x_{k})_{k\geq 1}$ with the property that $x_{k} \in A_{n_k}$ for each $k\in \Z_+$. Then,
there exists $\epsilon_0>0$ such that, for all $N\in \Z_+$, there exist
$n,m \geq N$ such that $\rho(A_n, A_m)\geq \epsilon_0$.
\end{lemma}

\begin{proof}
Suppose such an $\epsilon_0$ does not exist. Then, for each $\epsilon>0$ there exists $N_\epsilon\in \Z_+$ such that
$\rho(A_n, A_m)<\epsilon$ for all $n, m\geq N_{\epsilon}$. As $A_n$ is a
non-empty finite set for each $n\in \Z_+$, there exist 
$x_n' \in A_n$ and $x_m'\in A_m$ such that 
\begin{equation}\label{E: cauchy_seq}
  \rho(A_n, A_m)=\rho(x_n', x_m')<\epsilon, \ \forall n,m \geq N_\epsilon.
\end{equation}
We will now fix a numbering of $A_n=\{a_{n}^{(1)},\dots,a_n^{(d)}\}$ for each $n\in \Z_+$.

\medskip
\noindent{\textbf{Claim.} \emph{Let $I\subset \Z_+$ be an infinite set and $\epsilon>0$. With the condition as
in~\eqref{E: cauchy_seq}, there exist $(i_{\epsilon},j_{\epsilon})\in \{1,\dots,d\}\times\{1,\dots,d\}$ and 
an infinite set $I_\epsilon\subset I$ such that, writing $N'_{\epsilon}:=\inf I_\epsilon$,
$\rho(a_{N'_{\epsilon}}^{(i_\epsilon)}, a_m^{(j_\epsilon)})<\epsilon$ for all $m\in I_\epsilon \setminus \{N'_\epsilon\}$}.}
\smallskip

\noindent{Consider the set $L_\epsilon:=I\cap\{n: n\geq N_\epsilon\}$ where
$N_\epsilon$ is as in~\eqref{E: cauchy_seq}; clearly $L_\epsilon$ is an infinite set.
Let $N_\epsilon':=\inf L_\epsilon$. As the cardinality of $A_n$ is $d$ for each $n\in \Z_+$, for each
$m\in L_\epsilon \setminus \{ N'_\epsilon\}$ there exists $i_m\in\{1,\dots,d\}$ such that} 
\[
  \rho\big(a_{N_\epsilon'}^{(i_m)}, A_m\big)< \epsilon \quad \forall m \in L_\epsilon \setminus \{ N'_\epsilon\}.
\]
By Pigeonhole Principle, there exists $i_\epsilon \in \{1,\dots,d\}$ such that the set
\[
  J:=\big\{m\in L_\epsilon\setminus \{N'_\epsilon\} :\rho\big(a_{N'_\epsilon}^{(i_\epsilon)},
  A_m\big)<\epsilon  \big\}  
\]
is an infinite subset of $L_\epsilon$. Again, by Pigeonhole Principle there exists $j_\epsilon\in\{1,\dots,d\}$
and an infinite set $J_\epsilon\subset J$ such that 
\[
  \rho\big(a_{N'_\epsilon}^{(i_\epsilon)}, a_m^{(j_\epsilon)}\big)<\epsilon\quad \forall m\in J_\epsilon.
\]
Now consider $I_\epsilon:=\{N'_\epsilon\}\cup J_\epsilon$. Then, $I_\epsilon$ has all the desired properties. This proves the claim.
\hfill$\btl$
\smallskip

We will now consider $\epsilon_\nu=1/2^\nu$ for each $\nu\in \Z_+$, and use the above claim for each $\epsilon_{\nu}$. In what follows,
for simplicity, we will use $\nu$ instead of $1/2^{\nu}$ when it appears in a suffix (for
every $\nu \in \Z_+$).
Take $I=\Z_+$ and $\epsilon=1/2$ in the above claim; we get $(i_1, j_1)\in \{1,\dots,d\}\times \{1,\dots,d\}$ and
an infinite set $I_1\subset \Z_+$ with
$N_1'=\inf I_1$ such that $\rho\big(a_{N'_1}^{(i_1)}, a_m^{(j_1)}\big)<1/2$ for all $m\in I_1\setminus\{N'_1\}$.
For the next step we take $I=I_1\setminus\{N'_1\}$ and $\epsilon=1/2^2$ in above the claim. We get the pair
$(i_2, j_2)\in\{1.\dots,d\}\times \{1,\dots,d\}$ and an infinite set $I_2\subset I_1$ with 
\[
  \rho\big(a_{N_2'}^{(i_2)}, a_m^{(j_2)}\big)<\frac{1}{2^2} \quad \forall m\in I_2\setminus \{N_2'\}.
\]
After completing the $(\nu-1)$-st step, which yields an infinite set $I_{\nu-1}\subset \Z_+$, 
for the $\nu$-th step we apply the claim taking $I = I_{\nu-1}\setminus\{N'_{\nu-1}\}$
and $\epsilon = 1/2^{\nu}$. Continuing this process, we will get 
\[
  I_1\supset I_2\supset \cdots\supset I_{\nu} \supset \cdots 
\]
and pairs $(i_{\nu}, j_{\nu})$ such that 
\[
  \rho\big(a_{N'_{\nu}}^{(i_{\nu})}, a_m^{(j_{\nu} )}\big)<\frac{1}{2^{\nu}} \quad \forall m\in I_{\nu} \setminus\{N'_{\nu} \}. 
\]
As there are $d^2$ possibilities of the pair
$(i_{\nu}, j_{\nu})$ for each $\nu\in \Z_+$, again, there exist a pair $(i, j) \in \{1,\dots,d\}\times \{1,\dots,d\}$ and an increasing subsequence
$({\nu}_k)_{k\geq 1}\subset \Z_+$ such that $(i_{{\nu}_k}, j_{{\nu}_k})=(i, j)$ for each $k\in \Z_+$. So, we have 
\[
  I_{\nu_1}\supset I_{\nu_2}\supset \cdots \supset I_{\nu_k}\supset \cdots \text{ and } \rho(a_{N'_{\nu_k}}^{(i)}, 
  a_m^{(j)})<\frac{1}{2^{\nu_k}} \quad \forall m\in I_{\nu_k}\setminus\{N'_{\nu_k}\}, \; \forall k\in \Z_+\,.
\]
By construction, $(N'_{\nu_k})_{k\geq 1} \subset \Z_+$ is an increasing sequence.
Now define $x_k:=a_{N'_{\nu_k}}^{(i)}$. We will show that the sequence $(x_k)_{k\geq 1}$ is Cauchy.
To see this, let $M\in I_{\nu_{k+1}}\setminus\{N'_{\nu_{k+1}}\}$. Then,
\[
  \rho(x_k, x_{k+1})\leq \rho\big(a_{N'_{\nu_k}}^{(i)}, a_M^{(j)}\big)+\rho\big(a_M^{(j)}, 
  a_{N'_{\nu_{k+1}}}^{(i)}\big)<\frac{1}{2^{k-1}} \quad \forall k\in \Z_+,
\]
which establishes that $(x_k)_{k\geq 1}$ is Cauchy. Note that $x_k\in A_{N'_{\nu_k}}$ 
for each $k\in \Z_+$. This is a contradiction. This completes the proof of the lemma.
\end{proof}

Now we are in a position to present the proof of the Theorem~\ref{T: cara_covering}.
The notation and definitions stated in Section~\ref{S: geom_preli} will be in effect. Furthermore,
\textit{in distinguishing between ${\rm top}(X)$ and ${\rm top}(C_X)$, the conventions stated in
Section~\ref{SS: nota_conv} will be in effect.}
\smallskip

\begin{proof}[The proof of Theorem~\ref{T: cara_covering}]
Assume $p: X \to Y$ is a $d$-sheeted holomorphic covering map and $X$ is a Carath{\'e}odory hyperbolic space.
We prove that $Y$ is Carath{\'e}odory hyperbolic. To this end, let $x$ 
and $y$ be two distinct points in $Y$. Write
$p^{-1}\{x\}=\{\wt{x}_1,\dots,\wt{x}_d\}$ and $p^{-1}\{y\}=\{\wt{y}_1,\dots,\wt{y}_d\}$. Fix $\wt{y}\in p^{-1}\{y\}$.
As $X$ is Carath{\'e}odory hyperbolic, there exists $f_i\in \mathcal{O}(X, \D)$ such that $f_i(\wt{x}_i)=0$ and $f_i(\wt{y})>0$
for each $i=1,\dots,d$. Now define $f: X \to \D$ by $f:=\prod_{i=1}^df_i$. Then, $f(\wt{x}_i)=0$
for $i=1,\dots,d$, and $f(\wt{y})>0$. Now consider the following map $F:Y \to \G_d$ by
\begin{equation}\label{E: symmetrizied_map}
  F(z):=\big(\sigma_1(f(\wt{z}_1),\dots,f(\wt{z}_d)),\dots,\sigma_d(f(\wt{z}_1),\dots,f(\wt{z}_d))\big) \quad \forall z\in Y,
\end{equation}
where $p^{-1}\{z\}=\{\wt{z}_1,\dots,\wt{z}_d\}$ and $\sigma_i$ denotes the $i$-th elementary symmetric polynomial. By Lemma~\ref{L: sym_prod},
we have $F\in \mathcal{O}(Y, \G_d)$ and $F(y)\neq 0$. By construction, $F(x)=0$. Therefore,
\[
  C_Y(x, y)\geq C_{\G_d}(F(x), F(y))=C_{\G_d}(0, F(y))>0.
\]
The second inequality is due to the fact that $\G_d$ is Carath{\'e}odory hyperbolic. Thus, $Y$ is Carath{\'e}odory hyperbolic.
This completes the proof of~{$(1)$}.
\smallskip

Now assume ${\rm top}(X)={\rm top}(C_X)$. We already proved in the previous paragraph that $Y$ is Carath{\'e}odory
hyperbolic. We will now show that
${\rm top}(Y)={\rm top}(C_Y)$. To prove this, we use Lemma~\ref{L: cara_hyp_embedd}. Let $y\in Y$ and
$U\varsubsetneq Y$ be any open neighbourhood of $y$. Let $W$ be an evenly covered neighbourhood of $y$ and 
consider a relatively compact neighbourhood $V$ of $y$, $V\Subset U \cap W$.

\medskip
\noindent{\textbf{Claim.} \emph{$C_Y(\overline{V}, Y\setminus U) >0$}}.
\smallskip

\noindent{If not, there exist sequences $(x_n)_{n\geq 1} \subset \overline{V}$ and
$(y_n)_{n\geq 1} \subset Y\setminus U$ such that $C_Y(x_n, y_n) \to 0$ as $n\to \infty$. Write
$p^{-1}\{x_n\}=\{\wt{x}_n^{(1)},\dots,\wt{x}_n^{(d)}\}$
and $p^{-1}\{y_n\}=\{\wt{y}_n^{(1)},\dots,\wt{y}_n^{(d)}\}$.} By the choice of the neigbourhood $V$,
we have  $p^{-1}(\overline V)=\overline{p^{-1}(V)} \varsubsetneq p^{-1}(U)$. By hypothesis, $p^{-1}(\overline{V})$ 
is compact. Thus, $\overline{p^{-1}({V})}$ is compact. As ${\rm top}(X)={\rm top}(C_X)$, we have
\begin{equation}\label{E: cara_dist}
  C_X\big(\overline{p^{-1}(V)}, X \setminus p^{-1}(U)\big)=:r>0.
\end{equation}
Fix $N,M\in \Z_+$ and $\wt{y}_M\in p^{-1}(y_M)$. From~\eqref{E: cara_dist} we have $C_X(\wt{x}_N^{(i)} ,\wt{y}_M)\geq r$
for each $i=1,\dots,d$. There exist $f_i \in \mathcal{O}(X, \D)$ such that $f_i(\wt{x}_N^{(i)})=0$ and $f_i(\wt{y}_M)\geq r$
for each $i=1,\dots,d$. So, the function $f_{\wt{y}_M}$ defined by $f_{\wt{y}_M}:=\prod_{i=1}^d f_i$ is holomorphic,
$f_{\wt{y}_M}(\wt{x}_N^{(i)})=0$ for each $i=1,\dots,d$, and $f_{\wt{y}_M}(\wt{y}_M)\geq r^d$.
Now define $F^{\wt{y}_M}: Y \to \G_d$, with notations as in~\eqref{E: symmetrizied_map}, by
\[
  F^{\wt{y}_M}(z)=\big(\sigma_1\left(f_{\wt{y}_M}(\wt{z}_1),\dots, f_{\wt{y}_M}(\wt{z}_d)\right),\dots, 
  \sigma_d\left(f_{\wt{y}_M}(\wt{z}_1),\dots, f_{\wt{y}_M}(\wt{z}_d)\right)\big) \quad \forall z\in Y.
\]
Observe that $F^{\wt{y}_M}(x_N)=0$, and by Lemma~\ref{L: sym_prod} we have
\begin{equation}\label{E: pi_contained}
(\pi^{(d)})^{-1}\{F^{\wt{y}_M}(y_M)\} \subset \{w\in \D^d: \lVert w \rVert\geq r^d\}.
\end{equation}
Let us denote the set on the right-hand side of~\eqref{E: pi_contained} by $A$. From the discussion in the beginning
of Section~\ref{S: geom_preli}, we have $(\Psi_d\circ\pi_{Sym})|_{\D^d}=\pi^{(d)}|_{\D^d}$ and
$\Psi_d: {\rm Sym}(\D^d)\to \G_d$ is a biholomorphic map. We claim that $0$ is not a limit point of ${\pi^{(d)}(A)}$.
To see this, let $(\alpha_n)_{n\geq1}\subset {\pi^{(d)}(A)}$ be a sequence with $\alpha_n=(\alpha_{n,1},\dots,\alpha_{n,d})$ for each $n\in \Z_+$
and assume that $\alpha_n \to 0$. There exists $\beta_n=(\beta_{n,1},\dots,\beta_{n, d})\in A$
such that $\pi^{(d)}(\beta_n)=\alpha_n$ for each $n\in \Z_+$. So,
\[
\pi_{Sym}(\beta_n)=\Psi_d^{-1}\circ \pi^{(d)}(\beta_n)=\langle\beta_{n,1},\dots,\beta_{n, d}\rangle.
\]
As $\beta_n \in A$ for each $n\in \Z_+$, the sequence $\left(\pi_{Sym}(\beta_n)\right)_{n\geq 1}$
cannot converge to $0$. Also note that $\Psi_d(\langle0,\dots,0 \rangle)=(0,\dots,0)$ and $\Psi_d^{-1}$
is homeomorphic. So, $\alpha_n\to 0$ implies $\pi_{Sym}(\beta_n)=\Psi_d^{-1}(\alpha_n)\to 0$,
which is false.
Hence, $\left(\pi^{(d)}(\beta_n)\right)_{n\geq 1}$ cannot converge to $0$. Thus, we have 
\[
  \overline{\pi^{(d)}(A)} \cap \{0\}=\emptyset.
\]
By Theorem~\ref{T: top_eq_rs}, we have ${\rm top}(\G_d)={\rm top}(C_{\G_d})$. So, there exists $c>0$ such that 
\[
  C_{\G_d} \left(0, \pi^{(d)}(A)\right) >c.
\]
So, $C_{\G_d}\left(0, F^{\wt{y}_M}({y}_M)\right)>c$. By the contractivity property of $F^{\wt{y}_M}$ for 
Carath{\'e}odory distances, we have $C_Y(x_N, y_M)>c$. Now observe that $c$ depends only on $r$, i.e., on the sets $U$
and $V$, and not on $N$ and $M$. Thus, we have $C_Y(x_n, y_n)>c$ for all $n\in \Z_+$, which contradicts
$C_Y(x_n, y_n) \to 0$. Hence the claim.
\hfill$\btl$
\smallskip

As $y\in Y$ and was arbitrary, we have the condition~{$(1)$} of Lemma~\ref{L: cara_hyp_embedd}. Thus,
${\rm top}(Y)={\rm top}(C_Y)$.
This establishes part~{$(2)$}.
\smallskip

As the arguments establishing~$(2)$ and~$(4)$ are similar, let us first prove~$(4)$.
Assume $X$ is $C_X$-complete. We will prove that $Y$ is $C_Y$-complete. We already proved
that $Y$ is Carath{\'e}odory hyperbolic. Let $(x_n)_{n\geq 1} \subset Y$ be a $C_Y$-Cauchy sequence. Write $A_n:=
{p^{-1}\{x_n\}}=\{\wt{x}_n^{(1)},\dots,\wt{x}_n^{(d)}\}$ for each $n\in \Z_+$. To prove that
$(x_n)_{n\geq 1}$ is convergent with respect to ${\rm top}(Y)$, it is enough to show that there
exists a subsequence $(n_k)_{k\geq 1}\subset \Z_+$ and a sequence $(\wt{z}_{k})_{k\geq 1}\subset X$
such that $\wt{z}_{k} \in A_{n_k}$ for each $k\in \Z_+$ is a
$C_X$-Cauchy sequence. This is because, if $(\wt{z}_{k})_{k\geq 1}$ is $C_X$-Cauchy, as $X$ is $C_X$-complete, we have
${\wt{z}_{k}} \overset{X}{\longrightarrow} \wt{z}_0$. Continuity of $p$ implies that
$p(\wt{z}_{k}):=x_{n_k}\overset{Y}{\longrightarrow} p(\wt{z}_0)$. Now continuity of $C_Y$ 
implies that $x_{n_k} \overset{C_Y}{\longrightarrow} p(\wt{z}_0)$. As $(x_n)_{n\geq 1}$ is a
$C_Y$-Cauchy sequence, we have $x_n \overset{C_Y}{\longrightarrow} p(\wt{z}_0)$. Thus,~\cite[Theorem~1.7]
{dolai:rrsc25} applied to $X$ and~{$(2)$} of this result together implies that ${\rm top}(Y)={\rm top}(C_Y)$. 
So, $x_n \overset{Y}{\longrightarrow} p(\wt{z}_0)$.
\smallskip

It remains to establish the property stated above. To get a contradiction,
we assume that there is no subsequence $(n_k)_{k\geq 1}\subset \Z_+$ such that
a sequence of the form $(\wt{z}_{k})_{k\geq 1}$ such that
$\wt{z}_{k}\in A_{n_k}$, for each $k\in \Z_+$, is $C_X$-Cauchy. By the
Lemma~\ref{L: seq_lemma}, there exists $\epsilon_0$ such that for each $N\in \Z_+$, there exist $n, m \geq N$,
such that $C_X(A_n, A_m)\geq \epsilon_0$. Thus, there exist two sequences $(n_j)_{j\geq 1}$, $(m_j)_{j\geq 1} \subset \Z_+$ such that
\[
  n_1<m_1<n_2<m_2<\cdots<n_k<m_k<\cdots \quad \text{and} \quad C_X(A_{n_j}, A_{m_j})\geq \epsilon_0 \quad \forall j\in \Z_+.
\]
\textbf{Fix} $j\in \Z_+$ and $\wt{x}_{m_{j}}\in A_{m_{j}}$. There exists $f_{ij}\in \mathcal{O}(X, \D)$ 
such that $f_{ij}(\wt{x}_{n_{j}}^{(i)})=0$ and $f_{ij}(\wt{x}_{m_{j}})\geq \epsilon_0$ for 
each $i=1,\dots,d$. Now define $f_{\wt{x}_{m_{j}}}:=\prod_{i=1}^df_{ij}$ and 
$F^{\wt{x}_{m_{j}}}: Y \to \G_d$ by 
\[
  F^{\wt{x}_{m_{j}}}(z)=\left(\sigma_1\left(f_{\wt{x}_{m_{j}}}(\wt{z}_1),\dots, 
  f_{\wt{x}_{m_{j}}}(\wt{z}_d)\right),\dots, \sigma_d\left(f_{\wt{x}_{m_{j}}}(\wt{z}_1),\dots,
  f_{\wt{x}_{m_{j}}}(\wt{z}_d)\right)\right) \quad \forall z\in Y,
\]
the notations being as in~\ref{E: symmetrizied_map}.
Observe that $F^{\wt{x}_{m_{j}}}(x_{n_{j}})=0$, and by Lemma~\ref{L: sym_prod} we have
\begin{equation*}
  (\pi^{(d)})^{-1}\{F^{\wt{x}_{m_{j}}}(x_{m_{j}})\} \subset \{w\in \D^d: \lVert w \rVert\geq \epsilon_0^d\}.
\end{equation*}
Now, by the same argument as in proof of part~{$(2)$}, there exists $c>0$
such that $C_Y(x_{n_{j}}, x_{m_{j}})\geq c$ and this $c$ is independent of $n_{j}$ and $m_{j}$
and depends only on $\epsilon_0$. Thus, we have $C_Y(x_{n_j}, x_{m_j})\geq c$  for each $j\in \Z_+$. This contradicts
the fact that $(x_n)_{n\geq 1}$ is a $C_Y$-Cauchy sequence. So, there exists a $C_X$-Cauchy sequence
$(\wt{z}_{k})_{k\geq1}$ with the fact $\wt{z}_{k}\in A_{n_{k}}$ for each $k\in \Z_+$. Now, by the discussion in the previous
paragraph, we have $Y$ is $C_Y$-complete. This establishes part~{$(4)$}
\smallskip

We will now prove~{$(3)$}. Assume $X$ is $C_X$-finitely compact. We have already proved
that $Y$ is Carath{\'e}odory hyperbolic. Now
let $(x_n)_{n\geq 1}\subset Y$ be a sequence in $Y$ such that $(x_n)_{n\geq1}$ has no limit points in $Y$.
We will show that for any point $x_0\in Y$
\[
  C_Y(x_0, x_n) \to \infty \quad \text{as} \quad n \to \infty.
\]
To this end, fix $x_0\in Y$ and $\wt{x}_n \in p^{-1}\{x_n\}$ for each $n\geq 1$. The assumption that $(x_n)_{n\geq
1}$ has no limit points in $Y$ and the continuity of $p$ imply that $(\wt{x}_n)_{n\geq 1}$ has no limit points in 
$X$. Write
$p^{-1}\{x_0\}=\{\wt{x}_0^{(1)},\dots,\wt{x}_0^{(d)}\}$. As $X$ is $C_X$-finitely compact, 
for each $i=1,\dots,d$, we have $C_X(\wt{x}_0^{(i)}, \wt{x}_n)\to \infty$ as $n\to \infty$.
As there are finitely many $\wt{x}_0^{(i)}$, there exists a subsequence $(\wt{x}_{n_k})_{k\geq 1}$
such that for each $i=1,\dots,d$,
\[
  C_X\big(\wt{x}_0^{(i)}, \wt{x}_{n_k}\big)\geq \tanh^{-1}\left(1-\frac{1}{k}\right) \quad \forall k\in \Z_+.
\]
So, there exists $f_{ik}\in \mathcal{O}(X, \D)$ such that $f_{ik}(\wt{x}_0^{(i)})=0$ and
$f_{ik}(\wt{x}_{n_k})\geq \left(1-1/k\right)$ for each $i=1,\dots,d$, and for each
$k\in \Z_+$. Define $f_k:=\prod_{i=1}^d f_{ik}$ for each $k\in \Z_+$. Now define the
following map $F_k:Y \to \G_d$, with notations as in~\eqref{E: symmetrizied_map}, by
\[
  F_k(z):=\big(\sigma_1(f_k(\wt{z}_1),\dots,f_k(\wt{z}_d)),\dots,\sigma_d(f_k(\wt{z}_1),
  \dots,f_k(\wt{z}_d))\big) \quad \forall z\in Y.
\]
Observe 
that $f_k(\wt{x}_{n_k})\geq (1-1/k)^d$ for each $k\in \Z_+$. Now consider $w\in (\pi^{(d)})^{-1}\{F_k(x_{n_k})\} 
\subset \D^d$ (which depends on $k$). It follows from the proof of Lemma~\ref{L: sym_prod}
(see its second paragraph) that one of the coordinates of $w$ is always 
greater equal to $(1-1/k)^d$. So, $d_{\rm 
Euc}\left((\pi^{(d)})^{-1}\{F_k(x_{n_k})\}, \bdy\D^d\right)\to 0$ as $k\to \infty$. As $\pi^{(d)}$ is a proper 
map, we have $F_k(x_{n_k}) \to \bdy \G_d$. Since $\G_d$ is $C_{\G_d}$-finitely 
compact~\cite[Proposition~18]{zwonek:ftpspcm20}, we have 
\[
  C_{\G_{d}}\big(F_k(x_0), F_k(x_{n_k})\big)=C_{\G_d}\big(0, F_k(x_{n_k})\big)\to \infty \quad \text{as} \quad  k\to \infty. 
\]
By Lemma~\ref{L: sym_prod}, $F_k$ is holomorphic. Using the contractivity of $F_k$ for Carath{\'e}odory
distances, we get $C_Y(x_0, x_{n_k})\to \infty$ as $k\to \infty$.
To show $C_Y(x_0, x_n)\to \infty$ as $n\to \infty$, consider another subsequence $(y_{n_k})_{k\geq 1}\subset
(x_n)_{n\geq 1}$. As $(x_n)_{n\geq 1}$ has no limit 
points in $Y$,  the subsequence $(y_{n_k})_{k\geq 1}$ has no limit points. By the same argument as above, we get 
$(y_{n_{k_l}})_{l\geq 1} \subset {(y_{n_k})_{k\geq 1}}$ such that $C_Y(x_0, y_{n_{k_l}})\to 
\infty$ as $l\to \infty$. So, every subsequence of $(x_n)_{n\geq 1}$ has a further subsequence whose $C_Y$-distance
from $x_0$ diverges to infinity. Thus, $C_Y(x_0, x_n) \to \infty$ as $n\to \infty$. This implies $Y$ is $C_Y$-finitely 
compact. To see this, suppose there exist $w_0\in Y$ and $r>0$ such that the $\overline{B_{C_Y}(w_0, r)}$ is not 
compact with respect to ${\rm top}(Y)$. By \cite[Corollaire~4]{sibony: pdfhbmc75} applied to $X$ and part~{$(2)$}
of this result, we have ${\rm top}(Y)={\rm top}(C_Y)$. Thus, there exists a 
sequence $(w_n)_{n\geq 1}\subset \overline{B_{C_Y}(w_0, r)}$ such that $(w_n)_{n\geq 1}$ has no limit points in 
$Y$. Since our previous conclusion holds for \textit{any} $(x_n)_{n\geq 1}$ having no limit
points in $Y$ and \textit{any} $x_0\in Y$,
we get $C_Y(w_0, w_n)\to \infty$ as $n\to \infty$; this is a contradiction.
Thus, $Y$ is $C_Y$-finitely compact, which establishes~{$(3)$}.
\end{proof}

\subsection*{Declaration on AI use.}
The free model, dating back to July 2026, of Google Gemini was used to generate English
translations of the papers \cite{grauert:chccs55} and \cite{grauert:umeam62} (although I must
also acknowledge the help from Prof. Gautam Bharali over certain
omitted footnotes). No use of AI was made for any other purposes for this
article.

\subsection*{Acknowledgements.}
I would like to thank my thesis advisor, Prof. Gautam Bharali, 
for many invaluable discussions during the course of this work. The idea of Example~\ref{Ex: triples} was given
by him. I am also grateful to him for his advice on
the writing of this paper. This work is supported in part by a scholarship from the Prime Minister's Research 
Fellowship (PMRF) programme (fellowship no.~0202593) and by a DST-FIST grant (grant no.~DST FIST-2021 [TPN-700661]).

\end{document}